\documentclass[11pt,a4paper]{article}

\usepackage[utf8]{inputenc}
\usepackage[T1]{fontenc}
\usepackage[english]{babel}
\usepackage{amsmath,amssymb,amsthm}
\usepackage{graphicx}
\usepackage{geometry}
\usepackage{algorithm}
\usepackage{algpseudocode}
\usepackage{booktabs}
\usepackage{cite}
\usepackage{hyperref}
\theoremstyle{plain}
\newtheorem{theorem}{Theorem}
\newtheorem{lemma}{Lemma}
\newtheorem{corollary}{Corollary}
\newtheorem{proposition}{Proposition}
\theoremstyle{definition}
\newtheorem{definition}{Definition}
\newtheorem{remark}{Remark}

\title{\textbf{Hypodifferential Descent for Strongly Convex Max-Functions: Constant Stepsize, Two-Phase Rates, and Metric Scaling}}
\author{Majid E. Abbasov\thanks{St. Petersburg State University, SPbSU, 7/9 Universitetskaya nab., St. Petersburg, 199034 Russia (e-mail: abbasov.majid@gmail.com, m.abbasov@spbu.ru, ORCID: 0000-0003-1484-4733).}}

\date{}

\begin{document}

\maketitle

\begin{abstract}
Minimizing the pointwise maximum of a finite family of strongly convex and smooth functions is a central problem in nonsmooth optimization and worst-case machine learning. Existing first-order approaches face a fundamental dilemma: smoothing techniques, such as Nesterov smoothing, suffer from an approximation bias and a conditioning bottleneck that degrade iteration complexity to $\mathcal{O}(\varepsilon^{-1/2}\ln(1/\varepsilon))$, whereas existing analyses of classical hypodifferential descent provide sublinear rates for general nonsmooth convex objectives, with linear convergence requiring additional structural assumptions. In this paper, we address both limitations for finite maxima of strongly convex and smooth functions. First, we establish an explicit, line-search-free constant stepsize and derive a sharp two-phase convergence guarantee for classical hypodifferential descent: global linear convergence far from the optimum, followed by an $\mathcal{O}(1/\varepsilon)$ worst-case complexity bound near the solution. Second, we establish a global linear convergence guarantee for the gap-dependent scaled method, with an explicit problem-dependent contraction factor, under active-set regularity; consequently, the method achieves $\mathcal{O}(\ln(1/\varepsilon))$ iteration complexity without smoothing bias. Finally, we propose an adaptive gradient-scaled algorithm that requires no knowledge of the optimal value and guarantees strict monotonicity, while exhibiting fast empirical linear convergence. Experiments on ill-conditioned minimax and regularized Chebyshev regression problems are consistent with our theoretical results and demonstrate substantial reductions in outer iteration counts compared with constant-step, line-search, and Nesterov smoothing methods.

\medskip
\noindent\textbf{Keywords:} Minimax optimization $\cdot$ Nonsmooth convex optimization $\cdot$ Constructive nonsmooth analysis $\cdot$ Non-asymptotic convergence rate $\cdot$ Strong convexity $\cdot$ Line-search-free methods $\cdot$ Chebyshev regression

\medskip
\noindent\textbf{MSC 2020:} 90C25 $\cdot$ 90C47 $\cdot$ 49J52 $\cdot$ 65K05
\end{abstract}

\section{Introduction}

Finite minimax optimization problems of the form
\begin{equation}\label{eq:main_problem}
\min_{x \in \mathbb{R}^n} f(x), \qquad f(x) = \max_{i \in I} f_i(x), \qquad I = \{1, 2, \dots, s\},
\end{equation}
play a central role in nonsmooth optimization and arise naturally across a wide range of engineering and data-science applications. Classical examples include discrete Chebyshev approximation and spline fitting~\cite{DemyanovMalozemov1972, SukhorukovaUgon2017}, worst-case engineering design and minimax optimal control~\cite{Polak1997}, and nonsmooth cluster analysis, where codifferential methods have also been applied~\cite{DemyanovBagirov2002, Bagirov2016}. More recently, finite minimax formulations with strongly convex components have become central to robust optimization and worst-case regularized learning over scenarios or uncertainty sets~\cite{BenTal2009, Nesterov2018}.
Even when every component function $f_i : \mathbb{R}^n \to \mathbb{R}$ is smooth and strongly convex, the pointwise maximum $f(x)$ exhibits non-differentiable kinks wherever multiple active functions attain the maximum simultaneously. Because standard subdifferential mappings are discontinuous near such kinks, classical gradient methods fail to converge unless specialized nonsmooth techniques are employed.

Over the past decades, several algorithmic paradigms have been developed to solve~\eqref{eq:main_problem}. Subgradient methods~\cite{Nesterov2018} require minimal per-iteration cost, yet they are non-monotone and rely on diminishing stepsizes in the strongly convex regime, resulting in slow $\mathcal{O}(1/\varepsilon)$ iteration complexity. Smoothing techniques, endowed with explicit first-order complexity guarantees by Nesterov~\cite{Nesterov2005}, replace the nonsmooth maximum with a smooth $\mathrm{LogSumExp}$ surrogate and apply accelerated gradient methods. However, smoothing faces a fundamental accuracy--conditioning dilemma: achieving target accuracy $\varepsilon$ requires a small smoothing parameter $\mu = \mathcal{O}(\varepsilon)$, which inflates the smoothed gradient Lipschitz constant as $\mathcal{O}(1/\varepsilon)$ and degrades iteration complexity to $\mathcal{O}(\varepsilon^{-1/2}\ln(1/\varepsilon))$ while introducing an inherent approximation floor. Proximal bundle and level methods~\cite{Kiwiel1990, Lemarechal1995} maintain cutting-plane models stabilized by quadratic proximal terms, but their complexity depends on bundle-management heuristics and requires solving quadratic programs of growing dimension.

An alternative geometric paradigm stems from constructive nonsmooth analysis~\cite{DemyanovRubinov1995}. In classical convex and minimax analysis, directional derivatives are represented via subdifferentials~\cite{Rockafellar1970, DemyanovMalozemov1972}. To handle broader classes of nonsmooth functions, Demyanov, Rubinov, and Polyakova introduced quasidifferentials in the late 1970s and early 1980s~\cite{DemyanovPolyakovaRubinov1980, DemyanovVasilev1985}, representing the directional derivative as a sum of a maximum and a minimum of linear functions. While quasidifferentials enjoy a rich calculus and yield steepest descent directions, the corresponding set-valued mappings lack continuity in the Hausdorff metric, which can cause numerical descent algorithms to jam near kinks~\cite{Abbasov2017, Abbasov2023}. To overcome this discontinuity, Demyanov and Rubinov introduced codifferentials and hypodifferentials in the late 1980s and early 1990s~\cite{DemyanovRubinov1990, DemyanovRubinov1995}, trading positive homogeneity of the first-order increment approximation for Hausdorff continuity in the lifted space $\mathbb{R} \times \mathbb{R}^n$---a principle later extended to upper and lower coexhausters~\cite{AbbasovDemyanov2013, Abbasov2022}. For the convex max-function~\eqref{eq:main_problem}, the hypodifferential $df(x)$ retains both the value gaps $a_i = f_i(x) - f(x) \le 0$ and the gradients $v_i = f_i'(x)$ of all components. Projecting the origin onto $df(x)$ automatically incorporates nearly active components and generates a strict descent direction without any smoothing bias.

Earlier convergence studies of codifferential and truncated codifferential descent~\cite{Bagirov2010, Dolgopolik2018COAP} focused primarily on asymptotic convergence or general convex objectives, whereas non-asymptotic rates for hypodifferential and codifferential descent have more recently been investigated for general convex and piecewise-affine problems~\cite{Dolgopolik2020MCD, Dolgopolik2025Hypo}. In particular, an $\mathcal{O}(1/k)$ rate was established for HDD with Armijo-type steps~\cite{Dolgopolik2020MCD} and with a constant stepsize~\cite[Theorem~4.1]{Dolgopolik2025Hypo} for general nonsmooth convex functions with bounded sublevel sets. Linear convergence was proved in~\cite[Theorem~4.3]{Dolgopolik2025Hypo} for the stepsize $\alpha_k=1/|a_k|$ under the assumption that the hypodifferential mapping is exact; this assumption is not satisfied by the natural max-type hypodifferential of a maximum of curved strongly convex functions. The same paper also studies a proximal version of HDD, which generalizes the Pshenichnyi--Pironneau--Polak method~\cite{PironneauPolak1973, Polak1997}, and an accelerated variant of it with an $\mathcal{O}(1/k^2)$ rate for convex functions~\cite[Algorithm~3, Theorem~4.7]{Dolgopolik2025Hypo}. What has remained missing for finite maxima of $m$-strongly convex and $L$-smooth functions is an explicit line-search-free constant stepsize expressed directly through $m$, $L$, and the sublevel-set spread, a quantitative analysis of the transition between global linear and local sublinear regimes, and a metric-scaling mechanism that restores global linear convergence without quadratic proximal regularization.

In this paper, we address these questions for finite maxima of $m$-strongly convex and $L$-smooth functions. First, we derive an explicit \emph{a priori} constant stepsize bound $\alpha^* = \min\{1/M, 1/L\}$, where $M = f(x^0) - \displaystyle\min_{i \in I} \min_{x \in \mathbb{R}^n} f_i(x)$ denotes the sublevel-set function spread, together with a constructive initial-point upper bound $M_0 \ge M$, guaranteeing strict monotonic decrease $f(x^{k+1}) < f(x^k)$ at every iteration without line search. Second, we establish a two-phase convergence guarantee separated by the threshold $\Delta_k = f(x^k) - f^* = m$: classical constant-step HDD converges linearly when $\Delta_k \ge m$, whereas its guaranteed iteration complexity transitions to $\mathcal{O}(1/\varepsilon)$ inside the neighborhood $\Delta_k < m$, a rate we prove to be tight on an explicit one-dimensional example (Proposition~\ref{AM_hyp_descent_prop_tight}). Third, we diagnose the algebraic cause of this local slowdown as a degree mismatch between the linear role of $|a_k|$ in strong convexity and its quadratic appearance $a_k^2$ in the lifted Euclidean norm, and prove that dynamically scaling the value-gap coordinate via $\Delta_k$ establishes a global linear convergence guarantee with an explicit problem-dependent contraction factor under strict complementarity, achieving $\mathcal{O}(\ln(1/\varepsilon))$ iteration complexity without smoothing bias (comparable in spirit to non-degeneracy assumptions in regularized minimax methods). Finally, we design an adaptive gradient-scaled Algorithm~\ref{AM_hyp_descent_alg:adaptive_scaled_hdd} that requires no knowledge of $f^*$ and preserves strict monotonicity; while its linear convergence remains open theoretically, numerical experiments on minimax and regularized Chebyshev regression problems demonstrate substantial speedups over constant-step, exact line-search, and Nesterov smoothing methods.

%\paragraph{Organization.}
The paper is organized as follows. Section~\ref{AM_hyp_descent_sec2} introduces the problem assumptions, the hypodifferential formalism, and the constant-step HDD algorithm. Section~\ref{AM_hyp_descent_sec3} establishes uniform and constructive bounds on the sublevel-set spread $M$. Section~\ref{AM_hyp_descent_sec4} derives the per-iteration descent lemma and the admissible constant stepsize range. Section~\ref{AM_hyp_descent_sec5} proves the exact lower bound on the projection norm and the two-phase convergence theorem, along with a closed-form corollary for strongly convex quadratic forms. Section~\ref{AM_hyp_descent_sec6} analyzes the algebraic origin of the sublinear tail, establishes global linear convergence under coordinate scaling, and formulates the adaptive Algorithm~\ref{AM_hyp_descent_alg:adaptive_scaled_hdd}. Section~\ref{AM_hyp_descent_sec7} discusses the per-iteration quadratic programming complexity and reports numerical experiments on ill-conditioned minimax and regularized Chebyshev regression problems. Finally, Section~\ref{AM_hyp_descent_sec8} summarizes our main conclusions and outlines directions for future research.

\section{Problem Formulation and Algorithm}\label{AM_hyp_descent_sec2}

Consider the unconstrained minimization of the pointwise maximum of a finite family of smooth functions:
\[
f(x) = \max_{i \in I} f_i(x), \qquad I = \{1, 2, \dots, s\}, \qquad x \in \mathbb{R}^n.
\]
Throughout this paper, we assume that each component function $f_i : \mathbb{R}^n \to \mathbb{R}$ ($i \in I$) satisfies the following standard regularity conditions:
\begin{enumerate}
    \item \textbf{$L$-smoothness:} $f_i$ is continuously differentiable on $\mathbb{R}^n$, and its gradient $f_i'(x)$ is Lipschitz continuous with constant $L > 0$:
    \[
    \|f_i'(y) - f_i'(x)\| \le L\|y - x\| \qquad \forall x, y \in \mathbb{R}^n,\; \forall i \in I.
    \]
    \item \textbf{$m$-strong convexity:} $f_i$ is strongly convex on $\mathbb{R}^n$ with parameter $m > 0$ ($m \le L$), meaning that for all $x, y \in \mathbb{R}^n$ and all $i \in I$:
    \[
    f_i(y) \ge f_i(x) + \langle f_i'(x), y - x \rangle + \frac{m}{2}\|y - x\|^2.
    \]
\end{enumerate}

Since the pointwise maximum of $m$-strongly convex functions is itself $m$-strongly convex, the objective function $f(x)$ is coercive ($f(x) \to +\infty$ as $\|x\| \to \infty$) and attains its unique global minimum $f^* = f(x^*)$ at a unique point $x^* \in \mathbb{R}^n$. 

The following two definitions recall the standard hypodifferential formalism introduced by Demyanov and Rubinov~\cite{DemyanovRubinov1990, DemyanovRubinov1995}.

\begin{definition}[Hypodifferential of a Finite Maximum]
The hypodifferential of $f(x) = \displaystyle\max_{i \in I} f_i(x)$ at a point $x \in \mathbb{R}^n$ is the convex compact set in $\mathbb{R} \times \mathbb{R}^n$ defined as the convex hull:
\[
df(x) = C(x) = \operatorname{co}\left\{ [a_i, v_i],\; i \in I \;\middle|\; a_i = f_i(x) - f(x),\; v_i = f_i'(x) \right\} \subset \mathbb{R} \times \mathbb{R}^n.
\]
\end{definition}

We equip the lifted space $\mathbb{R} \times \mathbb{R}^n$ with the standard Euclidean inner product and norm: for any $z_1 = [\alpha_1, u_1]$ and $z_2 = [\alpha_2, u_2]$ in $\mathbb{R} \times \mathbb{R}^n$,
\[
\langle z_1, z_2 \rangle = \alpha_1 \alpha_2 + \langle u_1, u_2 \rangle, \qquad \|z_1\| = \sqrt{\alpha_1^2 + \|u_1\|^2}.
\]

\begin{definition}[Constant-Step Hypodifferential Descent]\label{AM_hyp_descent_def2}
Given an initial point $x^0 \in \mathbb{R}^n$ and a constant stepsize $\alpha > 0$, at each iteration $k = 0, 1, 2, \dots$:
\begin{enumerate}
    \item Compute the Euclidean projection of the origin $0_{n+1} = [0, 0_n] \in \mathbb{R} \times \mathbb{R}^n$ onto the convex compact set $C(x^k)$:
    \[
    p_k = \operatorname{proj}_{C(x^k)}(0_{n+1}) = [a_k, g_k] \in C(x^k).
    \]
       \item If $\|p_k\| = 0$ (i.e., $0_{n+1} \in C(x^k)$), terminate and return $x^k = x^*$ (indeed, $0_{n+1} = \sum_{i \in I}\lambda_i [a_i, v_i]$ with $a_i \le 0$ forces $\lambda_i = 0$ whenever $a_i < 0$, so $0 \in \operatorname{co}\{f_i'(x^k) : f_i(x^k) = f(x^k)\} = \partial f(x^k)$).
    \item Otherwise, update the iterate along the negative gradient-component direction $-g_k$:
    \[
    x^{k+1} = x^k - \alpha g_k.
    \]
\end{enumerate}
\end{definition}

\section{Boundedness of the Value Spread on the Initial Sublevel Set}\label{AM_hyp_descent_sec3}

Since $f(x^k) = \displaystyle\max_{i \in I} f_i(x^k)$, every vertex $[a_i, v_i]$ of $C(x^k)$ satisfies $a_i = f_i(x^k) - f(x^k) \le 0$. Because $C(x^k)$ is their convex hull, the first coordinate of any element $[a, v] \in C(x^k)$ is non-positive ($a \le 0$). In particular, the projection $p_k = [a_k, g_k] \in C(x^k)$ always satisfies $a_k \le 0$.

We now show that $|a_k| = -a_k$ is uniformly bounded from above along the entire trajectory, and that this bound can be computed constructively at $x^0$.

\begin{lemma}[Bound on the Value Spread Constant $M$]\label{AM_hyp_descent_lem1}
Let $f_i^* = \displaystyle\min_{x \in \mathbb{R}^n} f_i(x)$ denote the global minimum of the individual $m$-strongly convex component $f_i$ (as distinct from the minimax optimum $f^* = f(x^*)$). Define
\[
M = f(x^0) - \min_{i \in I} f_i^*.
\]
Then:
\begin{enumerate}
    \item For every point $x$ in the initial sublevel set $\mathcal{L}_0 = \{x \in \mathbb{R}^n : f(x) \le f(x^0)\}$ and every $[a, v] \in C(x)$, we have $-M \le a \le 0$. 
    \item The constant $M$ admits the constructive initial-point upper bound:
    \[
    M \le M_0 \stackrel{\mathrm{def}}{=} \max_{i \in I} \left[ f(x^0) - f_i(x^0) + \frac{1}{2m}\|f_i'(x^0)\|^2 \right].
    \]
\end{enumerate}
\end{lemma}

\begin{proof}
For any $x \in \mathcal{L}_0$ and any $i \in I$, we have the chain of inequalities
\[
f_i^* \le f_i(x) \le f(x) \le f(x^0).
\]
Using $f_i(x) \ge f_i^*$ and $f(x) \le f(x^0)$, we obtain for every vertex of $C(x)$:
\[
a_i = f_i(x) - f(x) \ge f_i^* - f(x^0) \ge \min_{j \in I} f_j^* - f(x^0) = -M.
\]
Since $C(x)$ is the convex hull of $\{[a_i, v_i]\}_{i \in I}$, the first coordinate $a$ of any element $[a, v] \in C(x)$ lies in $[-M, 0]$. Applying this to $p_k = [a_k, g_k] \in C(x^k)$ yields $-M \le a_k \le 0$.

Let $x_i^* = \displaystyle\arg\min_{x \in \mathbb{R}^n} f_i(x)$. By $m$-strong convexity of $f_i$ at $x^0$,
\[
f_i^* = f_i(x_i^*) \ge f_i(x^0) + \langle f_i'(x^0), x_i^* - x^0 \rangle + \frac{m}{2}\|x_i^* - x^0\|^2.
\]
Minimizing the right-hand side over $d = x_i^* - x^0 \in \mathbb{R}^n$ (attained at $d = -\frac{1}{m}f_i'(x^0)$) gives the standard Polyak--{\L}ojasiewicz lower bound:
\[
f_i^* \ge f_i(x^0) - \frac{1}{2m}\|f_i'(x^0)\|^2 \qquad \forall i \in I.
\]
Substituting this inequality into the definition of $M$ yields
\[
M = \max_{i \in I} \left( f(x^0) - f_i^* \right) \le \max_{i \in I} \left[ f(x^0) - f_i(x^0) + \frac{1}{2m}\|f_i'(x^0)\|^2 \right] = M_0. \qedhere
\]
\end{proof}

\begin{remark}
Note that $M \ge 0$ always holds because $f(x^0) \ge f_i(x^0) \ge f_i^*$ for all $i \in I$. If $M = 0$, then $x^0$ simultaneously minimizes every component $f_i$ and hence $x^0 = x^*$ is already optimal, so the algorithm terminates immediately without performing an update. Throughout the convergence analysis below, we therefore assume $M > 0$.
\end{remark}

\section{Per-Iteration Descent and Constant Stepsize Selection}\label{AM_hyp_descent_sec4}

\begin{lemma}[Per-Iteration Descent Lemma]\label{AM_hyp_descent_lem2}
Suppose $M > 0$, $x^k \in \mathcal{L}_0$, and the constant stepsize $\alpha$ satisfies
\[
0 < \alpha \le \min\left\{\frac{1}{M},\, \frac{2}{L}\right\}.
\]
Then the objective decrease at iteration $k$ obeys
\[
f(x^{k+1}) - f(x^k) \le -\alpha\left(1 - \frac{L\alpha}{2}\right)\|p_k\|^2.
\]
\end{lemma}

\begin{proof}
We first bound the linearized hypodifferential majorant $\displaystyle\max_{[a, v] \in C(x^k)} \left[ a - \langle v, \alpha g_k \rangle \right]$ from above. By the characterization property of the Euclidean projection $p_k = \operatorname{proj}_{C(x^k)}(0_{n+1}) = [a_k, g_k]$ of the origin onto the closed convex set $C(x^k)$, for every $[a, v] \in C(x^k)$ we have
\[
\langle 0_{n+1} - p_k,\, [a, v] - p_k \rangle \le 0.
\]
Expanding the inner product in $\mathbb{R} \times \mathbb{R}^n$ gives
\[
-a_k(a - a_k) - \langle g_k, v - g_k \rangle \le 0,
\] which implies
\[a_k a + \langle g_k, v \rangle \ge a_k^2 + \|g_k\|^2 = \|p_k\|^2,
\]
so that $-\langle v, g_k \rangle \le -\|p_k\|^2 + a_k a$. Consequently, for any $[a, v] \in C(x^k)$, the expression $a - \alpha\langle v, g_k\rangle$ satisfies
\[
a - \alpha \langle v, g_k \rangle
\le a + \alpha\left(-\|p_k\|^2 + a_k a\right)
= (1 + \alpha a_k)a - \alpha \|p_k\|^2.
\]

By Lemma \ref{AM_hyp_descent_lem1}, $a_k \ge -M$. Since the stepsize satisfies the key condition $0 < \alpha \le \frac{1}{M}$, it follows that
\[
1 + \alpha a_k \ge 1 - \alpha M \ge 1 - \frac{1}{M} \cdot M = 0.
\]
Because $a \le 0$, the product $(1 + \alpha a_k)a$ is non-positive, which yields
\begin{equation}\label{AM_hyp_descent_lem2_eq2}
\max_{[a, v] \in C(x^k)} \left[ a - \langle v, \alpha g_k \rangle \right] \le -\alpha \|p_k\|^2.
\end{equation}

To obtain a non-asymptotic bound valid for any admissible finite stepsize $\alpha$, we now replace the asymptotic remainder $o(\alpha)$ by an explicit quadratic upper bound. By the standard descent lemma for each $L$-smooth component $f_i$,
\[
f_i(x^k - \alpha g_k) \le f_i(x^k) - \langle f_i'(x^k), \alpha g_k \rangle + \frac{L\alpha^2}{2}\|g_k\|^2.
\]
Subtracting $f(x^k)$ from both sides and taking the maximum over $i \in I$, we obtain
\[
f(x^{k+1}) - f(x^k)
\le \max_{i \in I}\left[ f_i(x^k) - f(x^k) - \langle f_i'(x^k), \alpha g_k \rangle \right] + \frac{L\alpha^2}{2}\|g_k\|^2.
\]
Since the maximum of a linear function over a finite set of vertices coincides with its maximum over their convex hull $C(x^k)$, using~\eqref{AM_hyp_descent_lem2_eq2} and the upper bound $\|g_k\|^2 \le a_k^2 + \|g_k\|^2 = \|p_k\|^2$, we conclude that
\[
f(x^{k+1}) - f(x^k)
\le -\alpha \|p_k\|^2 + \frac{L\alpha^2}{2}\|p_k\|^2
= -\alpha\left(1 - \frac{L\alpha}{2}\right)\|p_k\|^2. \qedhere
\]
\end{proof}

Since $x^0 \in \mathcal{L}_0$ and the descent factor $\psi(\alpha) = \alpha\left(1 - \frac{L\alpha}{2}\right)$ is strictly positive for $0 < \alpha < \frac{2}{L}$, induction on $k$ via Lemma~\ref{AM_hyp_descent_lem2} guarantees that all iterates remain in $\mathcal{L}_0$ and the objective strictly decreases (whenever $\|p_k\| > 0$) for any constant stepsize satisfying $0 < \alpha \le \frac{1}{M}$ and $\alpha < \frac{2}{L}$. Because $\psi(\alpha)$ is strictly increasing on $\left[0, \frac{1}{L}\right]$ and attains its unconstrained maximum at $\alpha = \frac{1}{L}$, maximizing $\psi(\alpha)$ over this admissible range yields the constant stepsize
\[
\alpha^* = \min\left\{\frac{1}{M},\, \frac{1}{L}\right\}
\qquad \left(\text{or the constructive stepsize } \alpha_0^* = \min\left\{\frac{1}{M_0},\, \frac{1}{L}\right\}\right).
\]
Since $\alpha^* \le \frac{1}{L}$ implies $1 - \frac{L\alpha^*}{2} \ge \frac{1}{2}$, we obtain the fundamental per-iteration decrease bound:
\begin{equation}\label{eq:base_descent}
f(x^{k+1}) - f(x^k) \le -\frac{\alpha^*}{2}\|p_k\|^2.
\end{equation}

\section{Exact Lower Bound on the Projection Norm and Two-Phase Convergence}\label{AM_hyp_descent_sec5}

To establish non-asymptotic convergence rates, we derive a piecewise lower bound on the squared projection norm $\|p_k\|^2 = a_k^2 + \|g_k\|^2$ by minimizing an auxiliary strong-convexity estimate over all admissible values of $|a_k| \ge 0$ for a given optimality gap $\Delta_k = f(x^k) - f^* \ge 0$.

\begin{lemma}[Lower Bounds on the Hypodifferential Projection Norm]\label{AM_hyp_descent_lem3}
For the $m$-strongly convex objective $f(x)$, at any point $x^k \in \mathbb{R}^n$, the projection $p_k = [a_k, g_k] \in C(x^k)$ satisfies the piecewise lower bound:
\[
\|p_k\|^2 \ge
\begin{cases}
2m\Delta_k - m^2, & \text{if } \Delta_k \ge m, \\
\Delta_k^2, & \text{if } 0 \le \Delta_k < m.
\end{cases}
\]
In particular,
\[
\|p_k\|^2 \ge
\begin{cases}
m\Delta_k, & \text{if } \Delta_k \ge m, \\
\Delta_k^2, & \text{if } 0 \le \Delta_k < m.
\end{cases}
\]
Furthermore, for all $\Delta_k \ge 0$, the following single smooth lower bound holds:
\[
\|p_k\|^2 \ge 2m\left(\Delta_k + m - \sqrt{m^2 + 2m\Delta_k}\right).
\]
\end{lemma}

\begin{proof}
By $m$-strong convexity of each component $f_i$, for all $x^k, x^* \in \mathbb{R}^n$ and every $i \in I$,
\[
f_i(x^*) \ge f_i(x^k) + \langle f_i'(x^k), x^* - x^k \rangle + \frac{m}{2}\|x^* - x^k\|^2.
\]
Subtracting $f(x^k)$ and substituting $a_i = f_i(x^k) - f(x^k)$ and $v_i = f_i'(x^k)$ gives
\[
f_i(x^*) - f(x^k) \ge a_i + \langle v_i, x^* - x^k \rangle + \frac{m}{2}\|x^* - x^k\|^2.
\]
Since $f^* = f(x^*) = \displaystyle\max_{i \in I} f_i(x^*) \ge f_i(x^*)$, the left-hand side is bounded above by $f^* - f(x^k)$ for all $i \in I$. Expressing the projection $p_k = [a_k, g_k] \in C(x^k)$ as a convex combination $p_k = \displaystyle\sum_{i \in I} \lambda_i [a_i, v_i]$, where $\lambda_i \ge 0$, $\displaystyle\sum_{i \in I} \lambda_i = 1$ and taking the corresponding convex combination of these inequalities yields
\[
f^* - f(x^k) \ge a_k + \langle g_k, x^* - x^k \rangle + \frac{m}{2}\|x^* - x^k\|^2.
\]
Rearranging in terms of the optimality gap $\Delta_k = f(x^k) - f^* \ge 0$, we get
\[
\Delta_k \le -a_k - \langle g_k, x^* - x^k \rangle - \frac{m}{2}\|x^* - x^k\|^2.
\]
Completing the square with respect to $d = x^* - x^k$ bounds the last two terms from above:
\[
-\langle g_k, d \rangle - \frac{m}{2}\|d\|^2
= -\frac{m}{2}\left\|d + \frac{1}{m}g_k\right\|^2 + \frac{1}{2m}\|g_k\|^2
\le \frac{1}{2m}\|g_k\|^2.
\]
Using $a_k \le 0$ (so $-a_k = |a_k|$), we obtain the fundamental coupling inequality:
\begin{equation}\label{AM_hyp_descent_lem3_eq1}
\Delta_k \le |a_k| + \frac{1}{2m}\|g_k\|^2
\end{equation}
which implies 
\[\|g_k\|^2 \ge 2m\max\left\{0,\, \Delta_k - |a_k|\right\}.
\] Note that this derivation uses only $[a_k, g_k] \in C(x^k)$, so the inequality $\Delta_k \le |a| + \frac{1}{2m}\|v\|^2$ holds for \emph{every} element $[a, v] \in C(x^k)$.

Let $t = |a_k| \ge 0$. Then the squared projection norm satisfies
\[
\|p_k\|^2 = a_k^2 + \|g_k\|^2 \ge \varphi(t) \stackrel{\mathrm{def}}{=} t^2 + 2m\max\{0,\, \Delta_k - t\}.
\]
We now find the exact minimum of $\varphi(t)$ over $t \ge 0$:
\begin{itemize}
    \item For $t > \Delta_k$, $\varphi(t) = t^2 > \Delta_k^2 = \varphi(\Delta_k)$, so the global minimum is attained on the compact interval $[0, \Delta_k]$.
    \item On $[0, \Delta_k]$, $\varphi(t)$ coincides with the quadratic polynomial $t^2 - 2mt + 2m\Delta_k$, whose unconstrained minimizer on $\mathbb{R}$ is $t = m$. Consequently, the minimum of $\varphi(t)$ on $[0, \Delta_k]$ is
    \[
    \min_{t \ge 0} \varphi(t) =
    \begin{cases}
    2m\Delta_k - m^2, & \text{if } \Delta_k \ge m, \\
    \Delta_k^2, & \text{if } \Delta_k < m.
    \end{cases}
    \]
\end{itemize}
Moreover, whenever $\Delta_k \ge m$, we have $2m\Delta_k - m^2 = m\Delta_k + m(\Delta_k - m) \ge m\Delta_k$, which establishes the first claim.

Finally, to obtain a single smooth lower bound valid for all ratios of $m$ and $\Delta_k$, note that the sum of the two non-negative terms $t^2$ and $2m\max\{0, \Delta_k - t\}$ is at least their maximum:
\[
\varphi(t) = t^2 + 2m\max\{0,\, \Delta_k - t\} \ge \max\left\{t^2,\, 2m(\Delta_k - t)\right\}.
\]
On $t \ge 0$, $t^2$ is strictly increasing while $2m(\Delta_k - t)$ is strictly decreasing. Thus, the minimum of their maximum is attained at the unique nonnegative intersection point $t^* \ge 0$ solving $(t^*)^2 = 2m(\Delta_k - t^*)$, namely $t^* = \sqrt{m^2 + 2m\Delta_k} - m \in [0, \Delta_k]$ (with $t^* > 0$ whenever $\Delta_k > 0$, and $t^* = 0$ when $\Delta_k = 0$). Evaluating $(t^*)^2$ gives
\[
\|p_k\|^2 \ge \varphi(t) \ge (t^*)^2 = 2m\left(\Delta_k + m - \sqrt{m^2 + 2m\Delta_k}\right). \qedhere
\]
\end{proof}

\begin{theorem}[Two-Phase Convergence of Constant-Step HDD]\label{AM_hyp_descent_th1}
Let $f(x) = \displaystyle\max_{i \in I} f_i(x)$, where each $f_i$ is $m$-strongly convex and $L$-smooth ($0 < m \le L$). Suppose constant-step HDD starts at $x^0 \in \mathbb{R}^n$ and let $M = f(x^0) - \displaystyle\min_{i \in I} f_i^*$. If $M = 0$, then $x^0 = x^*$ and the method terminates immediately; otherwise, let
\[
\alpha^* = \min\left\{\frac{1}{M},\; \frac{1}{L}\right\}.
\]
Let $\Delta_k = f(x^k) - f^*$. Then the iterates converge to the unique global minimizer $x^*$ with the following complexity rates:
\begin{enumerate}
    \item Whenever $\Delta_k \ge m$, the objective residual decays linearly:
    \[
    \Delta_{k+1} \le \left(1 - \frac{\alpha^* m}{2}\right)\Delta_k.
    \]
    \item Once an iterate enters the region $\Delta_{k_0} < m$, if $\Delta_{k_0} = 0$ the method has already reached $x^*$ and terminates; otherwise ($0 < \Delta_{k_0} < m$), the residual satisfies the recurrence
    \[
    \Delta_{k+1} \le \Delta_k - \frac{\alpha^*}{2}\Delta_k^2,
    \]
    which yields the sublinear convergence rate for all $k > k_0$:
    \[
    f(x^k) - f^* \le \frac{2}{\alpha^*(k - k_0) + \frac{2}{\Delta_{k_0}}} = \mathcal{O}\left(\frac{1}{k}\right).
    \]

\end{enumerate}

All bounds above remain valid if $\alpha^*$ is replaced by the constructive stepsize $\alpha_0^* = \min\{1/M_0, 1/L\}$.
\end{theorem}

\begin{proof}
Let us substitute the piecewise lower bound of Lemma~\ref{AM_hyp_descent_lem3} into the per-iteration decrease inequality
\[
\Delta_{k+1} - \Delta_k \le -\frac{\alpha^*}{2}\|p_k\|^2,
\]
which follows from~\eqref{eq:base_descent}.

For $\Delta_k \ge m$, Lemma~\ref{AM_hyp_descent_lem3} ensures $\|p_k\|^2 \ge m\Delta_k$, directly yielding
\[
\Delta_{k+1} \le \left(1 - \frac{\alpha^* m}{2}\right)\Delta_k.
\]
Note that $\alpha^* m \le m/L \le 1$, so the contraction factor lies in $[1/2, 1)$.

For $\Delta_k < m$, Lemma \ref{AM_hyp_descent_lem3} ensures $\|p_k\|^2 \ge \Delta_k^2$, so 
\begin{equation}\label{AM_hyp_descent_th1_eq1}
\Delta_{k+1} \le \Delta_k - \frac{\alpha^*}{2}\Delta_k^2.
\end{equation}
If $\Delta_{k+1} = 0$, the exact solution is reached and no further iterations are needed. Otherwise, since $0 < \Delta_{k+1} \le \Delta_k$ by~\eqref{AM_hyp_descent_th1_eq1}, dividing~\eqref{AM_hyp_descent_th1_eq1} by $\Delta_k \Delta_{k+1}$ gives
\[
\frac{1}{\Delta_{k+1}} - \frac{1}{\Delta_k}
= \frac{\Delta_k - \Delta_{k+1}}{\Delta_k \Delta_{k+1}}
\ge \frac{\frac{\alpha^*}{2}\Delta_k^2}{\Delta_k \Delta_{k+1}}
= \frac{\alpha^*}{2}\,\frac{\Delta_k}{\Delta_{k+1}}
\ge \frac{\alpha^*}{2}.
\]
Summing this inequality from $k_0$ to $k - 1$ yields
\[
\frac{1}{\Delta_k} \ge \frac{1}{\Delta_{k_0}} + \frac{\alpha^*}{2}(k - k_0)
\implies
\Delta_k \le \frac{2}{\alpha^*(k - k_0) + \frac{2}{\Delta_{k_0}}}. \qedhere
\]
\end{proof}

\begin{corollary}[Strongly Convex Quadratic Functions]\label{AM_hyp_descent_cor1}
Suppose each component $f_i(x)$ is a strongly convex quadratic function:
\[
f_i(x) = \frac{1}{2}\langle A_i x, x \rangle + \langle b_i, x \rangle + c_i, \qquad m I_n \preceq A_i = A_i^\top \preceq L I_n \quad (0 < m \le L).
\]
Then the individual global minima $f_i^*$ admit the closed-form expression
\[
f_i^* = c_i - \frac{1}{2}\langle A_i^{-1} b_i, b_i \rangle,
\]
and the optimal constant stepsize is given explicitly by
\[
\alpha^* = \displaystyle\min\left\{\frac{1}{f(x^0) - \displaystyle\min_{i \in I}\left(c_i - \frac{1}{2}\langle A_i^{-1} b_i, b_i \rangle\right)},\; \frac{1}{L}\right\},
\]
for which all convergence guarantees of Theorem \ref{AM_hyp_descent_th1} hold.
\end{corollary}

\begin{proposition}[Tightness of the Local $\mathcal{O}(1/k)$ Rate]\label{AM_hyp_descent_prop_tight}
Let $n = 1$ and $f(x) = \max\{x + \frac{1}{2}x^2,\, -x + \frac{1}{2}x^2\} = |x| + \frac{1}{2}x^2$, which satisfies the problem assumptions with $m = L = 1$ and unique minimizer $x^* = 0$ ($f^* = 0$). For any initial point $x^0 \in (0, 1/2)$ and any constant stepsize $\alpha \in (0, 1]$, constant-step HDD generates iterates $x^k > 0$ satisfying $f(x^k) - f^* \ge \frac{c_0}{k + 1}$ for all $k \ge 0$ and some constant $c_0 > 0$.
\end{proposition}

\begin{proof}
At any $x \in (0, 1/2)$, $f(x) = x + \frac{1}{2}x^2$ and $C(x) = \operatorname{co}\{[0, 1 + x],\, [-2x, -1 + x]\}$. Parameterizing elements of $C(x)$ by $\lambda \in [0, 1]$ gives $a(\lambda) = -2\lambda x$ and $v(\lambda) = 1 + x - 2\lambda$. Minimizing $a(\lambda)^2 + v(\lambda)^2 = 4\lambda^2 x^2 + (1 + x - 2\lambda)^2$ over $\lambda \in [0, 1]$ yields $\lambda^* = \frac{1 + x}{2(1 + x^2)} \in (0, 1)$ and
\[
g(x) = v(\lambda^*) = \frac{(1 + x)x^2}{1 + x^2}.
\]
Notice that $0 < g(x) < x$ (since $x - g(x) = \frac{x(1 - x)}{1 + x^2} > 0$) and $g(x) \le 2x^2$ (since $\frac{1 + x}{1 + x^2} < 2$). Because $\alpha \in (0, 1]$, induction on $k$ ensures $0 < x^{k+1} = x^k - \alpha g(x^k) < x^k \le x^0 < \frac{1}{2}$ for all $k \ge 0$, together with
\[
x^{k+1} \ge x^k - 2\alpha (x^k)^2 = x^k (1 - 2\alpha x^k) \ge x^k (1 - 2\alpha x^0) > 0.
\]
Rearranging $x^k - x^{k+1} \le 2\alpha (x^k)^2$ and dividing by $x^k x^{k+1} > 0$ gives
\[
\frac{1}{x^{k+1}} - \frac{1}{x^k} = \frac{x^k - x^{k+1}}{x^k x^{k+1}} \le 2\alpha\,\frac{x^k}{x^{k+1}} \le \frac{2\alpha}{1 - 2\alpha x^0}.
\]
Summing this inequality from $0$ to $k - 1$ yields $\frac{1}{x^k} \le \frac{1}{x^0} + \frac{2\alpha}{1 - 2\alpha x^0}k$, whence
\[
f(x^k) - f^* \ge x^k \ge \frac{1}{\frac{1}{x^0} + \frac{2\alpha}{1 - 2\alpha x^0}k} \ge \frac{c_0}{k + 1} \qquad \forall k \ge 0,
\]
with $c_0 = \min\big\{x^0,\, \frac{1 - 2\alpha x^0}{2\alpha}\big\} > 0$. \qedhere
\end{proof}

\section{Algebraic Origin of the Sublinear Tail and Scaled HDD}\label{AM_hyp_descent_sec6}

As established in Theorem~\ref{AM_hyp_descent_th1}, standard constant-step HDD exhibits two distinct convergence phases: it initially converges linearly when $\Delta_k \ge m$, but once the iterates enter the neighborhood $\Delta_k < m$ of the minimizer, the rate degrades to sublinear $\mathcal{O}(1/k)$.

To understand why this slowdown occurs, recall from the proof of Lemma~\ref{AM_hyp_descent_lem3} that the guaranteed per-iteration decrease is governed by the minimum of the auxiliary function $\varphi(t) = t^2 + 2m\max\{0, \Delta_k - t\}$ over $t = |a_k| \ge 0$. While $\Delta_k \ge m$, the second (linear) term $2m(\Delta_k - t)$ dominates and drives fast linear convergence. Once $\Delta_k < m$, however, the minimum of $\varphi(t)$ shifts to $t = \Delta_k$, where the linear term vanishes and only the quadratic term $t^2 = \Delta_k^2$ remains, causing the method to slow down to $\mathcal{O}(1/k)$.

To prevent the linear term from vanishing, both terms in the lower bound must be balanced to the same $\mathcal{O}(\Delta_k)$ order of magnitude. Suppose we scale the first coordinate of every vertex in the hypodifferential by a weight $\mu_k > 0$, replacing $[a_i, v_i]$ with $[\mu_k a_i, v_i]$, and project the origin onto this scaled set to obtain $\tilde{p}_k = [\tilde{a}_k, g_k] = [\mu_k a_k, g_k]$. As we will prove in Lemma~\ref{AM_hyp_descent_lem4} below, the guaranteed per-iteration decrease of the resulting scaled step is governed by $\|\tilde{p}_k\|^2$. Setting $t = |a_k| = |\tilde{a}_k|/\mu_k$ and using the strong-convexity bound $\|g_k\|^2 \ge 2m\max\{0, \Delta_k - t\}$, we see that $\|\tilde{p}_k\|^2 = \tilde{a}_k^2 + \|g_k\|^2 = \mu_k^2 t^2 + \|g_k\|^2$ is bounded below by
\[
\varphi_{\mu_k}(t) = \mu_k^2 t^2 + 2m\max\{0, \Delta_k - t\} = \mu_k^2 \left( t^2 + 2\tilde{m}_k \max\{0, \Delta_k - t\} \right), \qquad \tilde{m}_k = \frac{m}{\mu_k^2},
\]
which shifts the regime-switching threshold from $m$ to $\tilde{m}_k = \frac{m}{\mu_k^2}$. Choosing $\mu_k = \sqrt{\frac{\rho m}{\Delta_k}}$ with any $\rho \ge 1$ (e.g., $\rho = 3/2$ in Theorem~\ref{AM_hyp_descent_thm:scaled_hdd} below) yields $\tilde{m}_k = \Delta_k / \rho \le \Delta_k$ and scales $\mu_k^2 \Delta_k^2$ to $\rho m \Delta_k$, keeping the method in the linear convergence regime for all $\Delta_k > 0$.

\begin{definition}[Scaled Hypodifferential and Descent Step]
For a scaling parameter $\mu_k > 0$, define the scaled hypodifferential of $f$ at $x^k$ as
\[
C_{\mu_k}(x^k) = \operatorname{co}\left\{ [\mu_k a_i, v_i],\; i \in I \;\middle|\; a_i = f_i(x^k) - f(x^k),\; v_i = f_i'(x^k) \right\} \subset \mathbb{R} \times \mathbb{R}^n.
\]
At iteration $k$, the scaled method computes the Euclidean projection
\[
\tilde{p}_k = \operatorname{proj}_{C_{\mu_k}(x^k)}(0_{n+1}) = [\tilde{a}_k, g_k] \in C_{\mu_k}(x^k),
\]
where $\tilde{p}_k = \sum_{i \in I} \lambda_i^{(k)} [\mu_k a_i, v_i]$ for some simplex weights $\lambda^{(k)} \in \mathcal{S}_s= \{\lambda \in \mathbb{R}^s_+ : \mathbf{1}^\top \lambda = 1\}$, and performs the update $x^{k+1} = x^k - \alpha_k g_k$ with stepsize $\alpha_k > 0$. We denote the associated unscaled first coordinate by
\[
\bar{a}_k := \sum_{i \in I} \lambda_i^{(k)} a_i = \frac{\tilde{a}_k}{\mu_k} \le 0.
\]
Note that $[\bar{a}_k, g_k] \in C(x^k)$, although in general it does not coincide with the Euclidean projection of the origin onto the unscaled hypodifferential $C(x^k)$.
\end{definition}

\begin{lemma}[Scaled Projection Norm and Descent Bound]\label{AM_hyp_descent_lem4}
Suppose $f$ is $m$-strongly convex and $L$-smooth ($0 < m \le L$). Then for any $\mu_k > 0$:
\begin{enumerate}
    \item The scaled projection norm satisfies the exact lower bound
    \begin{equation}\label{AM_hyp_descent_lem4_p}
    \|\tilde{p}_k\|^2 = \tilde{a}_k^2 + \|g_k\|^2 \ge \frac{2m}{\mu_k^2}\left(\mu_k^2 \Delta_k + m - \sqrt{m^2 + 2m\mu_k^2 \Delta_k}\right).
    \end{equation}
    \item If the stepsize $\alpha_k$ satisfies
   \begin{equation}\label{AM_hyp_descent_lem4_step}
       0 < \alpha_k \le \min\left\{ \frac{1}{\mu_k |\tilde{a}_k|},\; \frac{2}{L} \right\} = \min\left\{ \frac{1}{\mu_k^2 |\bar{a}_k|},\; \frac{2}{L} \right\}
    \end{equation}
    (with the first bound omitted when $\tilde{a}_k = 0$), then the objective decrease obeys
   \begin{equation}\label{AM_hyp_descent_lem4_descent}
    f(x^{k+1}) - f(x^k) \le -\alpha_k \left(1 - \frac{L\alpha_k}{2}\right)\|\tilde{p}_k\|^2.
    \end{equation}
\end{enumerate}
\end{lemma}

\begin{proof} Applying~\eqref{AM_hyp_descent_lem3_eq1} to the element $[\bar{a}_k, g_k] = [\tilde{a}_k/\mu_k, g_k] \in C(x^k)$ gives $\Delta_k \le \frac{|\tilde{a}_k|}{\mu_k} + \frac{1}{2m}\|g_k\|^2$. Setting $\tilde{t} = |\tilde{a}_k| \ge 0$, we get
\[
\|\tilde{p}_k\|^2 \ge \tilde{t}^2 + 2m\max\left\{0,\, \Delta_k - \frac{\tilde{t}}{\mu_k}\right\}.
\]
Substituting $\tilde{t} = \mu_k t$, the right-hand side becomes $\mu_k^2 \left(t^2 + \frac{2m}{\mu_k^2}\max\{0, \Delta_k - t\}\right)$, where the parenthesized term matches the auxiliary function $\varphi(t)$ in the proof of Lemma~\ref{AM_hyp_descent_lem3} with $m$ replaced by $\tilde{m}_k = \frac{m}{\mu_k^2}$. Applying the smooth lower bound of Lemma~\ref{AM_hyp_descent_lem3} with $\tilde{m}_k$ yields
\[
\|\tilde{p}_k\|^2 \ge \mu_k^2 \cdot \frac{2m}{\mu_k^2}\left(\Delta_k + \frac{m}{\mu_k^2} - \sqrt{\frac{m^2}{\mu_k^4} + \frac{2m\Delta_k}{\mu_k^2}}\right)
= \frac{2m}{\mu_k^2}\left(\mu_k^2 \Delta_k + m - \sqrt{m^2 + 2m\mu_k^2 \Delta_k}\right).
\]

The variational inequality for the projection $\tilde{p}_k = [\tilde{a}_k, g_k]$ onto $C_{\mu_k}(x^k)$ states that for every $[\mu_k a, v] \in C_{\mu_k}(x^k)$ 
\[
-\langle v, g_k \rangle \le -\|\tilde{p}_k\|^2 + \mu_k \tilde{a}_k a.
\]
If $\tilde{a}_k = 0$, this directly gives $a - \alpha_k \langle v, g_k \rangle \le a - \alpha_k \|\tilde{p}_k\|^2 \le -\alpha_k \|\tilde{p}_k\|^2$ since $a \le 0$. If $|\tilde{a}_k| > 0$, then $1 + \alpha_k \mu_k \tilde{a}_k = 1 - \alpha_k \mu_k |\tilde{a}_k| \ge 0$ whenever $0 < \alpha_k \le \frac{1}{\mu_k |\tilde{a}_k|}$, which again implies $a - \alpha_k \langle v, g_k \rangle \le -\alpha_k \|\tilde{p}_k\|^2$. Applying the $L$-smooth descent lemma completes the proof identically to Lemma~\ref{AM_hyp_descent_lem2}.

Finally, observe that $g_k = 0$ if and only if $\tilde{p}_k = 0$. Indeed, at least one component $i^* \in I$ attains $f(x^k)$, so the vertex $[0, v_{i^*}]$ belongs to $C_{\mu_k}(x^k)$. If $g_k = 0$, applying the projection variational inequality $\langle \tilde{p}_k, z \rangle \ge \|\tilde{p}_k\|^2$ to $z = [0, v_{i^*}]$ yields $0 = \langle [\tilde{a}_k, 0], [0, v_{i^*}] \rangle \ge \|\tilde{p}_k\|^2$, whence $\tilde{p}_k = 0$.
\end{proof}

Notice that for $\mu_k = 1$ (the unscaled hypodifferential), the first stepsize bound in~\eqref{AM_hyp_descent_lem4_step} reduces to $1/|a_k|$, which recovers the stepsize rule studied by Dolgopolik~\cite[Theorem~4.3]{Dolgopolik2025Hypo} for exact hypodifferentials, while the smoothness cap $2/L$ prevents unbounded stepsizes when curved ($m > 0$) components cause $|a_k|$ to vanish faster than $\Delta_k$.

When $\mu_k = \sqrt{\frac{3m}{2\Delta_k}}$, the stepsize condition in Lemma~\ref{AM_hyp_descent_lem4} allows choosing $\alpha_k = \min\left\{\frac{2\Delta_k}{3m|\bar{a}_k|},\, \frac{1}{L}\right\}$. To guarantee that this stepsize remains bounded away from zero near the minimizer $x^*$, we need an upper bound of the form $|\bar{a}_k| \le c\,\Delta_k$, which we now derive from the active-set structure at $x^*$.

Let $I(x^*) = \{i \in I : f_i(x^*) = f^*\}$ denote the active index set at $x^*$. If $I(x^*) \neq I$, define the strict inactivity gap
\[
\delta = f^* - \max_{j \in I \setminus I(x^*)} f_j(x^*) > 0;
\]
if $I(x^*) = I$, we set $\delta = +\infty$. We first show that under the standard non-degeneracy condition at $x^*$, the spread among active components around $x^*$ is bounded linearly by the optimality gap.

\begin{proposition}[Active-Set Regularity under Strict Complementarity]\label{AM_hyp_descent_prop}
Suppose that the active gradients $\{f_i'(x^*)\}_{i \in I(x^*)}$ are affinely independent and satisfy the strict complementarity condition
\begin{equation}\label{AM_hyp_descent_prop_zero}
0 = \sum_{i \in I(x^*)} \lambda_i^* f_i'(x^*)
\end{equation}
for some $\lambda_i^* > 0$, $i \in I(x^*)$, such that $\displaystyle\sum_{i \in I(x^*)} \lambda_i^* = 1$. Then there exist constants $\kappa \ge 1$ and $r_0 > 0$ such that
\begin{equation}\label{AM_hyp_descent_prop_regularity_cond}
f(x) - \min_{i \in I(x^*)} f_i(x) \le \kappa \big(f(x) - f^*\big) \qquad \forall x \in B(x^*, r_0).
\end{equation}
\end{proposition}

\begin{proof}
Since $I$ is finite and $f_j(x^*) < f^*$ for all $j \notin I(x^*)$, by continuity we can choose $r_0 > 0$ small enough so that $f(x) = \displaystyle\max_{i \in I(x^*)} f_i(x)$ for all $x \in \overline{B}(x^*, r_0)$. If $I(x^*) = \{i^*\}$, then $f(x) = f_{i^*}(x)$ throughout $B(x^*, r_0)$, so both sides of~\eqref{AM_hyp_descent_prop_regularity_cond} vanish and the claim holds with $\kappa = 1$.

Now suppose $|I(x^*)| \ge 2$, and let $W = \operatorname{span}\{f_i'(x^*)\}_{i \in I(x^*)}$ and $\mathcal{T} = W^\perp$. If $W = \{0\}$ (i.e., $f_i'(x^*) = 0$ for all $i \in I(x^*)$), then $h_W = 0$ and the bound below holds directly with $\kappa = \max\{1, (L - m)/m\}$ without requiring affine independence. Otherwise, $\dim W \ge 1$, so the unit sphere $S_W = \{d \in W : \|d\| = 1\}$ is nonempty and compact. For every $d \in S_W$, the continuous function $d \mapsto \displaystyle\max_{i \in I(x^*)} \langle f_i'(x^*), d \rangle$ is strictly positive: otherwise, \eqref{AM_hyp_descent_prop_zero} with $\lambda_i^* > 0$ would force $\langle f_i'(x^*), d \rangle = 0$ for all $i \in I(x^*)$, yielding $d \in W \cap \mathcal{T} = \{0\}$, a contradiction. By compactness of $S_W$, $\sigma \stackrel{\mathrm{def}}{=} \displaystyle\min_{d \in S_W} \max_{i \in I(x^*)} \langle f_i'(x^*), d \rangle > 0$, whence $\displaystyle\max_{i \in I(x^*)} \langle f_i'(x^*), h_W \rangle \ge \sigma \|h_W\|$ for every orthogonal decomposition $h = x - x^* = h_W + h_\mathcal{T}$ with $h_W \in W$ and $h_\mathcal{T} \in \mathcal{T}$.

By $m$-strong convexity of $f_i$ for each $i \in I(x^*)$ and $\langle f_i'(x^*), h_\mathcal{T} \rangle = 0$, we obtain
\begin{equation}\label{AM_hyp_descent_prop_proof_eq1}
f(x) - f^* \ge \max_{i \in I(x^*)} \left( \langle f_i'(x^*), h_W \rangle + \frac{m}{2}\|h\|^2 \right) \ge \sigma \|h_W\| + \frac{m}{2}\|h_\mathcal{T}\|^2.
\end{equation}
On the other hand, let $G_{\mathrm{loc}} = \displaystyle\max_{i \in I} \max_{x \in \overline{B}(x^*, r_0)} \|f_i'(x)\|$. For any $i, l \in I(x^*)$ and any $h = x - x^*$ with $\|h\| < r_0$, we have $\|h_W\|^2 \le r_0 \|h_W\|$, $\|h\|^2 = \|h_W\|^2 + \|h_\mathcal{T}\|^2$, and $\|f_i'(x^*) - f_l'(x^*)\| \le 2G_{\mathrm{loc}}$. Combining $L$-smoothness of $f_i$ with $m$-strong convexity of $f_l$ and $\langle f_i'(x^*) - f_l'(x^*), h_\mathcal{T} \rangle = 0$ gives
\[
f_i(x) - f_l(x) \le \langle f_i'(x^*) - f_l'(x^*), h_W \rangle + \frac{L - m}{2}\|h\|^2
\le \left(2G_{\mathrm{loc}} + \frac{L - m}{2}r_0\right)\|h_W\| + \frac{L - m}{2}\|h_\mathcal{T}\|^2.
\]
Setting $\kappa = \max\left\{1,\, \frac{2G_{\mathrm{loc}} + \frac{L-m}{2}r_0}{\sigma},\, \frac{L-m}{m}\right\}$ and invoking~\eqref{AM_hyp_descent_prop_proof_eq1}, we conclude that
\[
f(x) - \min_{l \in I(x^*)} f_l(x)
\le \kappa \sigma \|h_W\| + \kappa \frac{m}{2}\|h_{\mathcal{T}}\|^2
= \kappa \left( \sigma \|h_W\| + \frac{m}{2}\|h_{\mathcal{T}}\|^2 \right)
\le \kappa \big(f(x) - f^*\big),
\]
which establishes~\eqref{AM_hyp_descent_prop_regularity_cond}. \qedhere
\end{proof}

\begin{lemma}[Linear Value-Gap Bound near the Minimizer]\label{AM_hyp_descent_lem5}
Suppose Proposition~\ref{AM_hyp_descent_prop} applies, so that the active-set regularity condition~\eqref{AM_hyp_descent_prop_regularity_cond} holds, and let $G_0 = \displaystyle\max_{i \in I} \max_{x \in \mathcal{L}_0} \|f_i'(x)\|$. Define the explicit threshold $\bar{\Delta} > 0$ by $\bar{\Delta} = \frac{m r_0^2}{4}$ if $I(x^*) = I$, and by
\[
\bar{\Delta} = \min\left\{\frac{m r_0^2}{4},\; \frac{\delta}{4\kappa},\; \frac{\big(\sqrt{B^2 + 2A\delta} - B\big)^2}{4A^2}\right\} \qquad \left(A = \frac{L}{m},\quad B = G_0\sqrt{\frac{2}{m}}\right)
\]
if $I(x^*) \neq I$. Then whenever $x^k \in \mathcal{L}_0$ satisfies $0 < \Delta_k = f(x^k) - f^* \le \bar{\Delta}$ and 
$\mu_k = \sqrt{\frac{3m}{2\Delta_k}}$, the unscaled value gap satisfies
\[
|\bar{a}_k| \le c\,\Delta_k,
\]
where $c = \kappa$ if $I(x^*) = I$, and $c = \max\left\{\kappa,\, \frac{16 G_0^2}{3m\delta}\right\}$ if $I(x^*) \neq I$.
\end{lemma}

\begin{proof}
By $m$-strong convexity of $f$, $\|x^k - x^*\| \le \sqrt{\frac{2\Delta_k}{m}}$. Since $\bar{\Delta} \le \frac{m r_0^2}{4} < \frac{m r_0^2}{2}$, every $\Delta_k \le \bar{\Delta}$ guarantees $\|x^k - x^*\| < r_0$, and hence $x^k \in B(x^*, r_0)$. For every active index $i \in I(x^*)$, condition~\eqref{AM_hyp_descent_prop_regularity_cond} gives $|a_i| = f(x^k) - f_i(x^k) \le \kappa\Delta_k$.

Using the convex representation $\tilde{p}_k = \operatorname{proj}_{C_{\mu_k}(x^k)}(0_{n+1}) = [\tilde{a}_k, g_k] = \displaystyle\sum_{i \in I} \lambda_i^{(k)} z_i$ with $z_i = [\mu_k a_i, v_i]$ and the unscaled coordinate $\bar{a}_k = \displaystyle\sum_{i \in I} \lambda_i^{(k)} a_i = \frac{\tilde{a}_k}{\mu_k} \le 0$ defined above, we examine two regimes. If $I(x^*) = I$, then
\[
|\bar{a}_k| = \sum_{i \in I} \lambda_i^{(k)} |a_i| \le \kappa\Delta_k = c\,\Delta_k.
\]

Now suppose $I(x^*) \neq I$, so $\delta > 0$ by finiteness of $I$. Note that $x^* \in \mathcal{L}_0$ since $f(x^*) \le f(x^0)$, so $\|f_j'(x^*)\| \le G_0$. By $L$-smoothness, for every inactive index $j \notin I(x^*)$,
\[
f_j(x^k) \le f_j(x^*) + \|f_j'(x^*)\|\|x^k - x^*\| + \frac{L}{2}\|x^k - x^*\|^2
\le f^* - \delta + B\sqrt{\Delta_k} + A\Delta_k.
\]
By the definition of $\bar{\Delta}$ in the lemma statement, we have both $\bar{\Delta} \le \frac{\delta}{4\kappa}$ and $\sqrt{\bar{\Delta}} \le \frac{\sqrt{B^2 + 2A\delta} - B}{2A}$. The second inequality implies $B\sqrt{\bar{\Delta}} + A\bar{\Delta} \le \frac{\delta}{2}$ (since $\frac{\sqrt{B^2 + 2A\delta} - B}{2A}$ is the positive root of $A t^2 + B t - \frac{\delta}{2} = 0$), whereas the first yields $\kappa \Delta_k \le \frac{\delta}{4}$ for all $\Delta_k \le \bar{\Delta}$. Consequently, for all $\Delta_k \le \bar{\Delta}$, all $j \notin I(x^*)$, and all $i^* \in I(x^*)$,
\[
|a_j| = f(x^k) - f_j(x^k) \ge \Delta_k + \frac{\delta}{2} > \frac{\delta}{2}, \qquad |a_j| - |a_{i^*}| \ge \frac{\delta}{2} - \kappa\Delta_k \ge \frac{\delta}{4}.
\]
Consider two mutually exclusive cases for the inactive weights $\{\lambda_j^{(k)}\}_{j \notin I(x^*)}$:
\begin{itemize}
    \item If $\lambda_j^{(k)} = 0$ for all $j \notin I(x^*)$, only active indices participate in the convex combination, so $|\bar{a}_k| = \displaystyle\sum_{i \in I(x^*)} \lambda_i^{(k)} |a_i| \le \kappa\Delta_k$.
    \item If $\lambda_j^{(k)} > 0$ for at least one $j \notin I(x^*)$, pick any $i^* \in I(x^*)$. By the characterization property of the Euclidean projection $\tilde{p}_k = \operatorname{proj}_{C_{\mu_k}(x^k)}(0_{n+1})$, every vertex $z_i \in C_{\mu_k}(x^k)$ satisfies $\langle 0_{n+1} - \tilde{p}_k,\, z_i - \tilde{p}_k \rangle \le 0$, i.e., $\langle \tilde{p}_k, z_i \rangle \ge \|\tilde{p}_k\|^2$. Because
    \[
    \sum_{i \in I} \lambda_i^{(k)} \langle \tilde{p}_k, z_i \rangle = \left\langle \tilde{p}_k,\, \sum_{i \in I} \lambda_i^{(k)} z_i \right\rangle = \|\tilde{p}_k\|^2,
    \]
    every index with $\lambda_i^{(k)} > 0$ must attain equality; in particular, $\langle \tilde{p}_k, z_j \rangle = \|\tilde{p}_k\|^2$. Subtracting $\langle \tilde{p}_k, z_{i^*} \rangle \ge \|\tilde{p}_k\|^2$ from $\langle \tilde{p}_k, z_j \rangle = \|\tilde{p}_k\|^2$ yields
    \[
    \langle \tilde{p}_k,\, [\mu_k a_j, v_j] - [\mu_k a_{i^*}, v_{i^*}] \rangle \le 0
    \iff
    \mu_k |\tilde{a}_k| (|a_j| - |a_{i^*}|) \le \langle g_k, v_{i^*} - v_j \rangle.
    \]
    Using $|\tilde{a}_k| = \mu_k |\bar{a}_k|$, $|a_j| - |a_{i^*}| \ge \frac{\delta}{4}$, $\|g_k\| \le G_0$, and $\|v_{i^*} - v_j\| \le 2G_0$, we obtain
    \[
    \mu_k^2 |\bar{a}_k| \frac{\delta}{4} \le 2 G_0^2 \implies \frac{3m}{2\Delta_k} |\bar{a}_k| \frac{\delta}{4} \le 2 G_0^2 \implies |\bar{a}_k| \le \frac{16 G_0^2}{3m\delta}\,\Delta_k.
    \]
\end{itemize}
Combining both cases gives $|\bar{a}_k| \le c\,\Delta_k$ with $c = \max\left\{\kappa,\, \frac{16 G_0^2}{3m\delta}\right\}$. \qedhere
\end{proof}

\begin{theorem}[Global Linear Convergence of Scaled HDD]\label{AM_hyp_descent_thm:scaled_hdd}
Suppose that $M > 0$ and the active-set regularity condition~\eqref{AM_hyp_descent_prop_regularity_cond} holds. At each nonoptimal iterate $x^k$ ($\Delta_k > 0$), let Scaled HDD set $\mu_k = \sqrt{\frac{3m}{2\Delta_k}}$ and
\[
\alpha_k =
\begin{cases}
\min\left\{\dfrac{2\Delta_k}{3m|\bar{a}_k|},\; \dfrac{1}{L}\right\}, & \text{if } |\bar{a}_k| > 0, \\[8pt]
\dfrac{1}{L}, & \text{if } \bar{a}_k = 0
\end{cases}
\]
(terminating if $\Delta_k = 0$). Then:
\begin{enumerate}
    \item For every nonoptimal iterate $x^k$, $\|\tilde{p}_k\|^2 \ge \frac{2}{3}m\Delta_k$ and the objective residual decays strictly monotonically:
    \[
    \Delta_{k+1} \le \left(1 - \frac{\alpha_k m}{3}\right)\Delta_k.
    \]
    \item Once $\Delta_k \le \bar{\Delta}$ (with $\bar{\Delta}$ from Lemma~\ref{AM_hyp_descent_lem5}), the stepsize is bounded below by $\underline{\alpha}_{\mathrm{loc}} = \min\left\{\frac{2}{3mc}, \frac{1}{L}\right\} > 0$. Moreover, across the entire trajectory, the stepsize admits the uniform positive lower bound
    \[
    \underline{\alpha}_{\mathrm{glob}} = \min\left\{\frac{2\bar{\Delta}}{3mM},\; \frac{2}{3mc},\; \frac{1}{L}\right\} > 0,
    \]
    and Scaled HDD converges at a global linear rate with problem-dependent contraction factor:
    \[
    \Delta_{k+1} \le \left(1 - \frac{\underline{\alpha}_{\mathrm{glob}} m}{3}\right)\Delta_k \qquad \forall k \ge 0.
    \]
\end{enumerate}
\end{theorem}

\begin{proof}
Substituting $\mu_k^2 = \frac{3m}{2\Delta_k}$ into claim~\eqref{AM_hyp_descent_lem4_p} of Lemma~\ref{AM_hyp_descent_lem4} gives
\[
\|\tilde{p}_k\|^2 \ge \frac{4\Delta_k}{3}\left(\frac{3}{2}m + m - \sqrt{m^2 + 3m^2}\right) = \frac{2}{3}m\Delta_k.
\]
Furthermore, since $\mu_k^2 = \frac{3m}{2\Delta_k}$, the stepsize $\alpha_k$ satisfies condition~\eqref{AM_hyp_descent_lem4_step} of Lemma~\ref{AM_hyp_descent_lem4} and guarantees $1 - \frac{L\alpha_k}{2} \ge \frac{1}{2}$. Applying the descent bound~\eqref{AM_hyp_descent_lem4_descent} of Lemma~\ref{AM_hyp_descent_lem4} together with $\|\tilde{p}_k\|^2 \ge \frac{2}{3}m\Delta_k$ yields
\begin{equation}\label{AM_hyp_descent_thm:scaled_hdd_eq1}
\Delta_{k+1} - \Delta_k \le -\frac{\alpha_k}{2}\|\tilde{p}_k\|^2 \le -\frac{\alpha_k m}{3}\Delta_k.
\end{equation}
In particular, $\{f(x^k)\}$ is strictly decreasing, so every iterate $x^k$ remains in the initial sublevel set $\mathcal{L}_0$.

Whenever $0 < \Delta_k \le \bar{\Delta}$, Lemma~\ref{AM_hyp_descent_lem5} guarantees $|\bar{a}_k| \le c\,\Delta_k$, whence $\frac{2\Delta_k}{3m|\bar{a}_k|} \ge \frac{2}{3mc}$ (if $|\bar{a}_k| > 0$) and $\alpha_k \ge \underline{\alpha}_{\mathrm{loc}} = \min\left\{\frac{2}{3mc}, \frac{1}{L}\right\} > 0$. On the other hand, whenever $\Delta_k > \bar{\Delta}$, since $[\bar{a}_k, g_k] \in C(x^k)$ and $x^k \in \mathcal{L}_0$, Lemma~\ref{AM_hyp_descent_lem1} yields $|\bar{a}_k| \le M$, so $\frac{2\Delta_k}{3m|\bar{a}_k|} \ge \frac{2\bar{\Delta}}{3mM}$ (if $|\bar{a}_k| > 0$) and $\alpha_k \ge \min\left\{\frac{2\bar{\Delta}}{3mM}, \frac{1}{L}\right\} > 0$. Combining both regimes shows that $\alpha_k \ge \underline{\alpha}_{\mathrm{glob}} > 0$ at every nonoptimal iteration. Substituting $\alpha_k \ge \underline{\alpha}_{\mathrm{glob}}$ into~\eqref{AM_hyp_descent_thm:scaled_hdd_eq1} completes the proof. \qedhere
\end{proof}

\begin{remark}[Effect of the Scaling Factor]\label{AM_hyp_descent_rem:scaling_factor}
The specific coefficient $3/2$ in Theorem~\ref{AM_hyp_descent_thm:scaled_hdd} is chosen for algebraic convenience so that $\sqrt{m^2 + 2m\mu_k^2\Delta_k}$ simplifies directly to $2m$. More generally, setting $\mu_k = \sqrt{\frac{\rho m}{\Delta_k}}$ for any $\rho > 0$ yields $\|\tilde{p}_k\|^2 \ge c_1(\rho)\,m\Delta_k$ with $c_1(\rho) = \frac{2}{\rho}\big(\rho + 1 - \sqrt{1 + 2\rho}\big) \in (0, 2)$ strictly increasing in $\rho$, while repeating Lemma~\ref{AM_hyp_descent_lem5} gives $|\bar{a}_k| \le c(\rho)\Delta_k$ with $c(\rho) = \max\left\{\kappa,\, \frac{8G_0^2}{\rho m \delta}\right\}$ (dropping the second term when $I(x^*) = I$). Consequently, the local stepsize lower bound becomes $\underline{\alpha}_{\mathrm{loc}}(\rho) = \min\left\{\frac{1}{\rho\kappa m},\, \frac{\delta}{8G_0^2},\, \frac{1}{L}\right\}$. Letting $\alpha_c = \min\left\{\frac{\delta}{8G_0^2},\, \frac{1}{L}\right\}$ and $\rho^* = \frac{1}{\kappa m \alpha_c} = \max\left\{\frac{L}{\kappa m},\, \frac{8G_0^2}{\kappa m \delta}\right\}$, we see that for $0 < \rho \le \rho^*$ the step bound stays constant at $\alpha_c$ while $c_1(\rho)$ increases, whereas for $\rho > \rho^*$ the product $\underline{\alpha}_{\mathrm{loc}}(\rho) c_1(\rho) = \frac{4}{\kappa m(1 + \sqrt{1 + 2\rho})^2}$ strictly decreases to zero. Thus, $\rho^*$ optimizes the local guaranteed contraction bound $\underline{\alpha}_{\mathrm{loc}}(\rho) c_1(\rho)$ (for the global contraction bound, the optimal choice of $\rho$ may differ because $\underline{\alpha}_{\mathrm{glob}}(\rho)$ also involves the far-regime step bound $\bar{\Delta}/(\rho m M)$), and excessive scaling ($\mu_k \to \infty$) degrades the guaranteed rate by shrinking the admissible stepsize.
\end{remark}

\subsection{Constructive Adaptive Scaling Algorithm}\label{AM_hyp_descent_sec6.1}

While Theorem~\ref{AM_hyp_descent_thm:scaled_hdd} uses the exact optimality gap $\Delta_k = f(x^k) - f^*$ to set $\mu_k = \sqrt{\frac{3m}{2\Delta_k}}$, the optimal value $f^*$ is unavailable in practice. To motivate an implementable proxy, observe that at the minimizer $x^*$ there exist multipliers $\lambda_i^* \ge 0$, $i \in I(x^*)$, with $\sum_{i \in I(x^*)} \lambda_i^* = 1$ such that the smooth $m$-strongly convex and $L$-smooth surrogate function $\bar{f}(x) = \sum_{i \in I(x^*)} \lambda_i^* f_i(x)$ satisfies $\bar{f}'(x^*) = 0$. Consequently, its gradient norm obeys
\[
m\|x^k - x^*\| \le \|\bar{f}'(x^k)\| \le L\|x^k - x^*\|,
\]
while strong convexity of $f$ yields $\Delta_k \ge \frac{m}{2}\|x^k - x^*\|^2$. Near $x^*$, where active offsets $a_i = f_i(x^k) - f(x^k)$ are small, the lower bound $\|\bar{f}'(x^k)\| \ge m\|x^k - x^*\|$ motivates using $\|g_k\|$ as a heuristic surrogate for $\sqrt{2m\Delta_k}$ (even though $\|g_k\|$ need not admit a uniform comparison with $\|\bar{f}'(x^k)\|$ in general).

Replacing $\sqrt{2m\Delta_k}$ by $\|g_k\|$ in $\mu_k = \frac{\sqrt{3}m}{\sqrt{2m\Delta_k}}$ yields the practical, $f^*$-free gradient-based scaling rule:
\[
\mu_{k+1} = \max\left\{ 1,\; \frac{\sqrt{3}m}{\|g_k\|} \right\}.
\]
The lower safeguard $\mu_{k+1} \ge 1$ preserves the standard unscaled hypodifferential step far from the minimizer (when $\|g_k\| \ge \sqrt{3}m$) without shrinking the value-gap coordinate. By Lemma~\ref{AM_hyp_descent_lem4}, $g_k \neq 0$ whenever $\|\tilde{p}_k\| > 0$, so the ratio $\sqrt{3}m / \|g_k\|$ is always well-defined prior to termination. Unlike the gap-dependent rule in Theorem~\ref{AM_hyp_descent_thm:scaled_hdd}, this adaptive heuristic does not currently admit a uniform positive lower bound on $\alpha_k$, so its linear convergence rate is not established theoretically; however, Lemma~\ref{AM_hyp_descent_lem4} still guarantees strict monotonic descent at every nonstationary step without line search.

\begin{algorithm}[htbp]
\caption{Adaptive Scaled Hypodifferential Descent}
\label{AM_hyp_descent_alg:adaptive_scaled_hdd}
\begin{algorithmic}[1]
\Require Component functions $f_i$ and gradients $f_i'$ ($i \in I$), strong convexity modulus $m > 0$, smoothness constant $L > 0$, initial point $x^0 \in \mathbb{R}^n$, stopping tolerance $\varepsilon \ge 0$.
\State Set $k \gets 0$ and $\mu_0 \gets 1$.
\Loop
    \State Compute $a_i \gets f_i(x^k) - f(x^k)$ and $v_i \gets f_i'(x^k)$ for all $i \in I$.
    \State Solve $\lambda^{(k)} \in \displaystyle\arg\min_{\lambda \in \mathcal{S}_s} \left\| \displaystyle\sum_{i \in I} \lambda_i [\mu_k a_i, v_i] \right\|^2$ and set $\tilde{p}_k = [\tilde{a}_k, g_k] \gets \left[\mu_k \displaystyle\sum_{i \in I} \lambda_i^{(k)} a_i,\, \displaystyle\sum_{i \in I} \lambda_i^{(k)} v_i\right]$.
    \If{$\|\tilde{p}_k\| \le \varepsilon$}
        \State \Return $x^k$
    \EndIf
    \State Set $\alpha_k \gets \min\big\{\frac{1}{\mu_k |\tilde{a}_k|},\, \frac{1}{L}\big\}$ if $|\tilde{a}_k| > 0$, and $\alpha_k \gets \frac{1}{L}$ otherwise.
    \State Update $x^{k+1} \gets x^k - \alpha_k g_k$, $\mu_{k+1} \gets \max\big\{1,\, \frac{\sqrt{3}m}{\|g_k\|}\big\}$, and $k \gets k + 1$.
\EndLoop
\end{algorithmic}
\end{algorithm}

\begin{remark}[Strict Relaxation and Stopping Guarantee of Algorithm~\ref{AM_hyp_descent_alg:adaptive_scaled_hdd}]
At every iteration of Algorithm~\ref{AM_hyp_descent_alg:adaptive_scaled_hdd}, the stepsize $\alpha_k > 0$ satisfies Lemma~\ref{AM_hyp_descent_lem4} and $1 - \frac{L\alpha_k}{2} \ge \frac{1}{2}$. Consequently, the generated sequence is strictly monotone:
\[
f(x^{k+1}) \le f(x^k) - \frac{\alpha_k}{2}\|\tilde{p}_k\|^2 < f(x^k) \qquad (\text{whenever } \|\tilde{p}_k\| > 0),
\]
without requiring any trial evaluations of $f(x)$. Furthermore, since $\mu_k \ge 1$ implies $|\bar{a}_k| \le |\tilde{a}_k| \le \|\tilde{p}_k\|$ and $\|g_k\| \le \|\tilde{p}_k\|$, the coupling inequality~\eqref{AM_hyp_descent_lem3_eq1} guarantees that upon termination ($\|\tilde{p}_k\| \le \varepsilon$),
\[
f(x^k) - f^* \le |\bar{a}_k| + \frac{\|g_k\|^2}{2m}\le \varepsilon + \frac{\varepsilon^2}{2m}.
\]
Thus, any prescribed objective accuracy $\eta > 0$ is guaranteed by setting $\varepsilon = \sqrt{m^2 + 2m\eta} - m$.
\end{remark}

\section{Per-Iteration Complexity and Numerical Experiments}\label{AM_hyp_descent_sec7}

\subsection{Reduction to Simplex Quadratic Programming}

At each iteration, computing the projection $\tilde{p}_k = \operatorname{proj}_{C_{\mu_k}(x^k)}(0_{n+1})$ over all $s = |I|$ component functions amounts to solving an $s$-dimensional convex quadratic program over the unit simplex $\mathcal{S}_s = \{\lambda \in \mathbb{R}^s_+ : \mathbf{1}^\top \lambda = 1\}$:
\[
\min_{\lambda \in \mathcal{S}_s} \left\| \sum_{i=1}^s \lambda_i [\mu_k a_i, v_i] \right\|^2
= \min_{\lambda \in \mathcal{S}_s} \langle \tilde{G}_k \lambda, \lambda \rangle, \qquad \tilde{G}_k = \mu_k^2 a a^\top + V^\top V \in \mathbb{R}^{s \times s},
\]
where $a = (a_1, \dots, a_s)^\top \in \mathbb{R}^s$ and $V = [v_1, \dots, v_s] \in \mathbb{R}^{n \times s}$. Given an optimal weight vector $\lambda^{(k)} \in \mathcal{S}_s$,
 the projection is recovered via $\tilde{a}_k = \mu_k (a^\top \lambda^{(k)})$ and $g_k = V \lambda^{(k)}$. Forming the dense Gram matrix $\tilde{G}_k$ requires $\mathcal{O}(s^2 n)$ arithmetic operations. The subsequent $s$-dimensional simplex QP can be solved via standard active-set or interior-point methods, where each linear-algebra step scales as $\mathcal{O}(s^3)$ and the total subproblem cost depends on the solver iteration count and tolerance; when $s \ll n$ and the QP solver requires a moderate number of iterations, Gram matrix formation dominates the per-iteration work.

\subsection{Ill-Conditioned Minimax Experiment with Strongly Convex Quadratics}

To validate our theoretical analysis statistically, we evaluate the algorithms over $20$ independent random instances of minimizing the maximum of $s = 6$ strongly convex quadratic functions in dimension $n = 20$:
\[
f(x) = \max_{i \in \{1, \dots, 6\}} \left( \frac{1}{2}\langle A_i x, x \rangle + \langle b_i, x \rangle + c_i \right), \qquad x \in \mathbb{R}^{20}.
\]
Using MATLAB with fixed random seed \texttt{rng(42)}, each symmetric positive-definite matrix $A_i = Q_i \Lambda_i Q_i^\top$, where $Q_i^\top Q_i = I_{20}$, is generated via QR factorization of an i.i.d.\ standard Gaussian matrix and has eigenvalues linearly spaced in $[m, L]$ with $m = 1$ and $L = 40$, so that the condition number is $L/m = 40$.
 To construct $b_i$ and $c_i$, we prescribe target gradients $g_i^* = f_i'(x^*)$ and target values $f_i(x^*)$ at the unique global minimizer $x^* = (1, 1, \dots, 1)^\top$: for the three active components ($f_1(x^*) = f_2(x^*) = f_3(x^*) = f^* = 5.0$), $g_1^*, g_2^* \sim \mathcal{N}(0, I_{20})$ are i.i.d.\ standard Gaussian vectors and $g_3^* = -(0.3\,g_1^* + 0.2\,g_2^*)/0.5$, ensuring that $0$ lies strictly inside $\operatorname{co}\{g_1^*, g_2^*, g_3^*\}$; for the three inactive components ($f_4(x^*) = 3.5$, $f_5(x^*) = 2.0$, $f_6(x^*) = 0.0$), the target gradients $g_4^*, g_5^*, g_6^* \sim \mathcal{N}(0, 4I_{20})$ are drawn independently.

Given $A_i$, $g_i^*$, and $f_i(x^*)$, the parameters $b_i$ and $c_i$ are uniquely recovered via
\[
b_i = g_i^* - A_i x^*, \qquad c_i = f_i(x^*) - \frac{1}{2}\langle A_i x^*, x^* \rangle - \langle b_i, x^* \rangle.
\]
By construction, $0 \in \operatorname{co}\{g_1^*, g_2^*, g_3^*\}$ and $f_i(x^*) \le 5.0$ for all $i \in I$, so $x^* = (1, 1, \dots, 1)^\top$ and $f^* = 5.0$ are exact for every generated instance by convexity. All runs start from $x^0 = x^* + 2.5(\cos 1, \cos 2, \dots, \cos 20)^\top$ and solve each simplex QP subproblem using MATLAB's \texttt{quadprog} (interior-point-convex algorithm with optimality and step tolerances $10^{-15}$). We compare five variants of hypodifferential descent (HDD):
\begin{itemize}
    \item \emph{Classic HDD ($\alpha^*$):} Definition~\ref{AM_hyp_descent_def2} with the theoretical constant stepsize $\alpha^* = \min\{1/M, 1/L\}$.
    \item \emph{Constructive HDD ($\alpha_0^*$):} Definition~\ref{AM_hyp_descent_def2} with the initial-point constant stepsize $\alpha_0^* = \min\{1/M_0, 1/L\}$ from Lemma~\ref{AM_hyp_descent_lem1}.
        \item \emph{Steepest HDD ($\alpha_k^{\text{opt}}$):} Unscaled HDD with line search $\alpha_k = \arg\min_{\alpha \ge 0} f(x^k - \alpha g_k)$, approximated via \texttt{fminbnd} (tolerance $10^{-14}$) on a bracketed interval $[0, \alpha_{\max}]$ obtained by doubling from $2/m$.
    \item \emph{Scaled HDD (Theorem~\ref{AM_hyp_descent_thm:scaled_hdd}):} Theoretical scaled method with $\mu_k = \sqrt{3m/(2\Delta_k)}$ and $\alpha_k = \min\{2\Delta_k/(3m|\bar{a}_k|),\, 1/L\}$.
    \item \emph{Adaptive HDD (Algorithm~\ref{AM_hyp_descent_alg:adaptive_scaled_hdd}):} Constructive gradient-scaled method with $\mu_{k+1} = \max\{1,\, \sqrt{3}m / \|g_k\|\}$ without knowledge of $f^*$.
\end{itemize}

\begin{figure}[h!]
\centering
\includegraphics[width=0.7\textwidth]{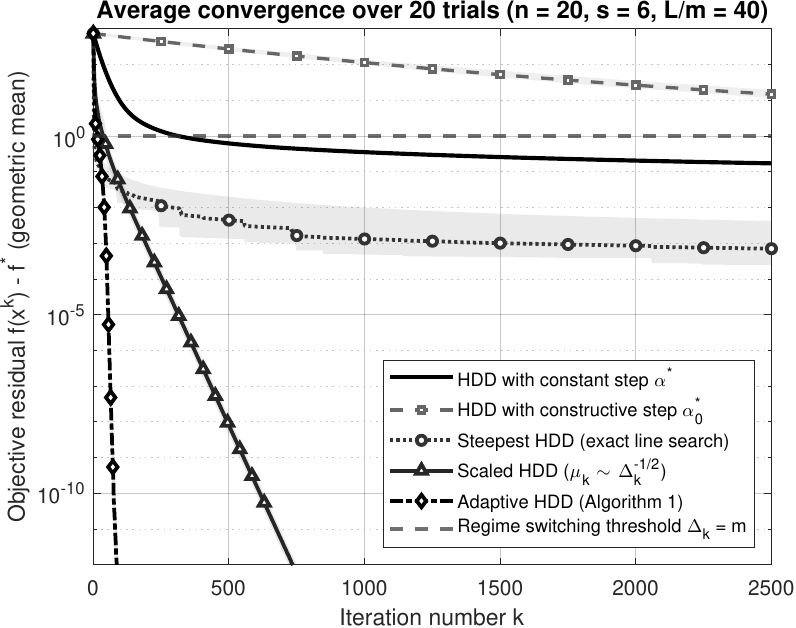}
\caption{Geometric mean convergence trajectories and interquartile ($25\%$--$75\%$) bands of $f(x^k) - f^*$ over $20$ trials on the ill-conditioned minimax problem with $n=20$, $s=6$, $L/m = 40$.}
\label{AM_hyp_descent_fig1}
\end{figure}

Table~\ref{AM_hyp_descent_tab1:results} reports the median iteration counts and interquartile ranges ($[25\%, 75\%]$ percentiles) across all $20$ trials required to reach $f(x^k) - f^* \le \varepsilon$ within a budget of $2500$ iterations (unsuccessful runs are treated as exceeding $2500$, and the success count out of $20$ is shown in parentheses whenever fewer than all $20$ trials converged). Figure~\ref{AM_hyp_descent_fig1} shows the corresponding geometric mean trajectories along with the interquartile ($25\%$--$75\%$) bands.

\begin{table}[htbp]
\centering
\small
\caption{Median iterations and interquartile ranges ($[25\%, 75\%]$) required to achieve $f(x^k) - f^* \le \varepsilon$ over $20$ random trials on the minimax problem with $n=20$, $s=6$, $m=1$, $L=40$.}
\label{AM_hyp_descent_tab1:results}
\begin{tabular}{lcccc}
\toprule
\textbf{Algorithm} & $\varepsilon = 10^{-1}$ & $\varepsilon = 10^{-3}$ & $\varepsilon = 10^{-6}$ & $\varepsilon = 10^{-10}$ \\
\midrule
Classic HDD ($\alpha^*$) & $>2500$ ($1/20$) & $>2500$ ($0/20$) & $>2500$ ($0/20$) & $>2500$ ($0/20$) \\
Constructive HDD ($\alpha_0^*$) & $>2500$ ($0/20$) & $>2500$ ($0/20$) & $>2500$ ($0/20$) & $>2500$ ($0/20$) \\
Steepest HDD ($\alpha_k^{\text{opt}}$) & $60$ ($[26, 86]$) & $>2500$ ($9/20$) & $>2500$ ($0/20$) & $>2500$ ($0/20$) \\
Scaled HDD (Theorem~\ref{AM_hyp_descent_thm:scaled_hdd}) & $73$ ($[64, 92]$) & $188$ ($[178, 208]$) & $368$ ($[359, 388]$) & $610$ ($[600, 630]$) \\
Adaptive HDD (Algorithm~\ref{AM_hyp_descent_alg:adaptive_scaled_hdd}) & $\mathbf{32}$ ($\mathbf{[28, 36]}$) & $\mathbf{47}$ ($\mathbf{[45, 52]}$) & $\mathbf{60}$ ($\mathbf{[56, 64]}$) & $\mathbf{75}$ ($\mathbf{[70, 82]}$) \\
\bottomrule
\end{tabular}
\end{table}

The numerical results are consistent with our theoretical predictions across the tested random instances.

First, constant-step HDD ($\alpha^*$) exhibits rapid linear decay until crossing the horizontal threshold $\Delta_k = m = 1$, where the trajectory bends sharply into the sublinear $\mathcal{O}(1/k)$ regime of Theorem~\ref{AM_hyp_descent_th1}, with only $1$ of $20$ trials reaching $10^{-1}$ within $2500$ iterations.

Second, while Steepest HDD performs substantially better at moderate accuracy (median $60$ iterations to reach $10^{-1}$), its empirical convergence also stagnates at higher accuracy inside the $m$-neighborhood of the kink, with only $9$ of $20$ trials reaching $10^{-3}$ (median $>2500$) and none reaching $10^{-6}$ within $2500$ iterations. This observation aligns with the projection geometry in Lemma~\ref{AM_hyp_descent_lem3} and motivates further theoretical study of exact line search.

Third, metric scaling eliminates the kink-induced slowdown in practice. Scaled HDD and the $f^*$-free Algorithm~\ref{AM_hyp_descent_alg:adaptive_scaled_hdd} converge across all $20$ trials down to $10^{-10}$ in median $610$ ($[600, 630]$) and $75$ ($[70, 82]$) iterations, respectively, without line search. Moreover, Adaptive HDD empirically outperforms the conservative $\rho = 3/2$ choice in Scaled HDD (median $75$ versus $610$ iterations), which aligns with the heuristic motivation in Section~\ref{AM_hyp_descent_sec6.1} (since $\mu_k$ and $\|g_k\|$ were not logged, this does not constitute a direct verification of Remark~\ref{AM_hyp_descent_rem:scaling_factor}).

\subsection{Application to Regularized Chebyshev Regression}

To further evaluate the practical performance of the proposed algorithms on a structured application problem in higher dimension, we consider $\ell_2$-regularized Chebyshev ($\ell_\infty$) linear regression:
\[
\min_{x \in \mathbb{R}^n} \left\{ \|Ax - b\|_\infty + \frac{\gamma}{2}\|x\|^2 \right\}
= \min_{x \in \mathbb{R}^n} \max_{i \in \{1, \dots, 2q\}} f_i(x),
\]
where $A \in \mathbb{R}^{q \times n}$ is a measurement matrix with rows $r_j^\top$ ($j = 1, \dots, q$), $b \in \mathbb{R}^q$ is a noisy observation vector, and $\gamma > 0$ is a regularization parameter. Here $s = 2q$ quadratic components are given by
\[
f_{2j-1}(x) = \langle r_j, x \rangle - b_j + \frac{\gamma}{2}\|x\|^2, \qquad
f_{2j}(x) = -\langle r_j, x \rangle + b_j + \frac{\gamma}{2}\|x\|^2 \qquad (j = 1, \dots, q).
\]
Each component has Hessian $\nabla^2 f_i(x) = \gamma I_n$, so $m = L = \gamma$. Moreover, by Corollary~\ref{AM_hyp_descent_cor1}, the individual minima admit the closed-form expressions $f_{2j-1}^* = -b_j - \frac{\|r_j\|^2}{2\gamma}$ and $f_{2j}^* = b_j - \frac{\|r_j\|^2}{2\gamma}$.

We test $20$ independent random instances with $n = 100$, $q = 30$ ($s = 60$), and $\gamma = 1.0$ using MATLAB with fixed random seed \texttt{rng(123)}. In each trial, $A = U \Sigma V^\top$ is constructed from random orthonormal factors $U \in \mathbb{R}^{q \times q}$, $V \in \mathbb{R}^{n \times q}$ (obtained via \texttt{orth} applied to i.i.d.\ standard Gaussian matrices) and singular values linearly spaced in $[0.2, 5.0]$; the observation vector is $b = A x_{\mathrm{true}} + \xi$, where $x_{\mathrm{true}} \sim \mathcal{N}(0, n^{-1} I_n)$ and $\xi_j \sim \mathcal{U}[-0.25, 0.25]$ models bounded uniform noise. For each generated instance, the reference optimal value $f^*$ is computed independently by solving the equivalent epigraph quadratic program using \texttt{quadprog} with tolerances $10^{-15}$. Starting from $x^0 = 0_{100}$, the initial optimality gap across the $20$ trials is $\Delta_0 = 0.5499 \pm 0.1483$, so almost all trials start directly inside the local phase $\Delta_0 < m = 1$ (and any trial with $\Delta_0 \ge 1$ enters the local phase within the first few iterations).

In addition to our HDD variants, we benchmark against Nesterov's smoothing technique~\cite{Nesterov2005}, which minimizes the smooth surrogate $f_\tau(x) = \tau \ln \sum_{i=1}^s \exp(f_i(x)/\tau)$ starting from $x^0 = 0_{100}$ via Nesterov's accelerated gradient method for strongly convex functions~\cite[Section~2.2]{Nesterov2018} with Lipschitz constant $L_\tau = \gamma + \max_{j \in \{1, \dots, q\}} \|r_j\|^2 / \tau$ and momentum parameter $\beta_{\mathrm{N}} = \frac{1 - \sqrt{m/L_\tau}}{1 + \sqrt{m/L_\tau}}$ for two smoothing parameters: $\tau = 10^{-2}$ and $\tau = 10^{-4}$. All methods are evaluated using the exact original nonsmooth objective residual $f(x^k) - f^*$, so the smoothing approximation error is retained in the reported residuals.

\begin{table}[htbp]
\centering
\small
\caption{Median iterations and interquartile ranges ($[25\%, 75\%]$) required to achieve $f(x^k) - f^* \le \varepsilon$ over $20$ random trials on regularized Chebyshev regression with $n=100$, $q=30$, $s=60$, $m=L=1$.}
\label{AM_hyp_descent_tab2:chebyshev}
\begin{tabular}{lcccc}
\toprule
\textbf{Algorithm} & $\varepsilon = 10^{-1}$ & $\varepsilon = 10^{-3}$ & $\varepsilon = 10^{-6}$ & $\varepsilon = 10^{-9}$ \\
\midrule
Classic HDD ($\alpha^*$) & $54$ ($[42, 60]$) & $>1000$ ($0/20$) & $>1000$ ($0/20$) & $>1000$ ($0/20$) \\
Constructive HDD ($\alpha_0^*$) & $54$ ($[42, 60]$) & $>1000$ ($0/20$) & $>1000$ ($0/20$) & $>1000$ ($0/20$) \\
Scaled HDD (Theorem~\ref{AM_hyp_descent_thm:scaled_hdd}) & $\mathbf{1}$ ($\mathbf{[1, 1]}$) & $\mathbf{1}$ ($\mathbf{[1, 2]}$) & $\mathbf{3}$ ($\mathbf{[2, 4]}$) & $\mathbf{4}$ ($\mathbf{[4, 4]}$) \\
Adaptive HDD (Algorithm~\ref{AM_hyp_descent_alg:adaptive_scaled_hdd}) & $2$ ($[2, 2]$) & $6$ ($[5, 6]$) & $8$ ($[8, 10]$) & $10$ ($[9, 10]$) \\
Nesterov Smoothing ($\tau = 10^{-2}$) & $38$ ($[34, 41]$) & $>1000$ ($0/20$) & $>1000$ ($0/20$) & $>1000$ ($0/20$) \\
Nesterov Smoothing ($\tau = 10^{-4}$) & $440$ ($[362, 462]$) & $>1000$ ($0/20$) & $>1000$ ($0/20$) & $>1000$ ($0/20$) \\
\bottomrule
\end{tabular}
\end{table}

\begin{figure}[h!]
\centering
\includegraphics[width=0.85\textwidth]{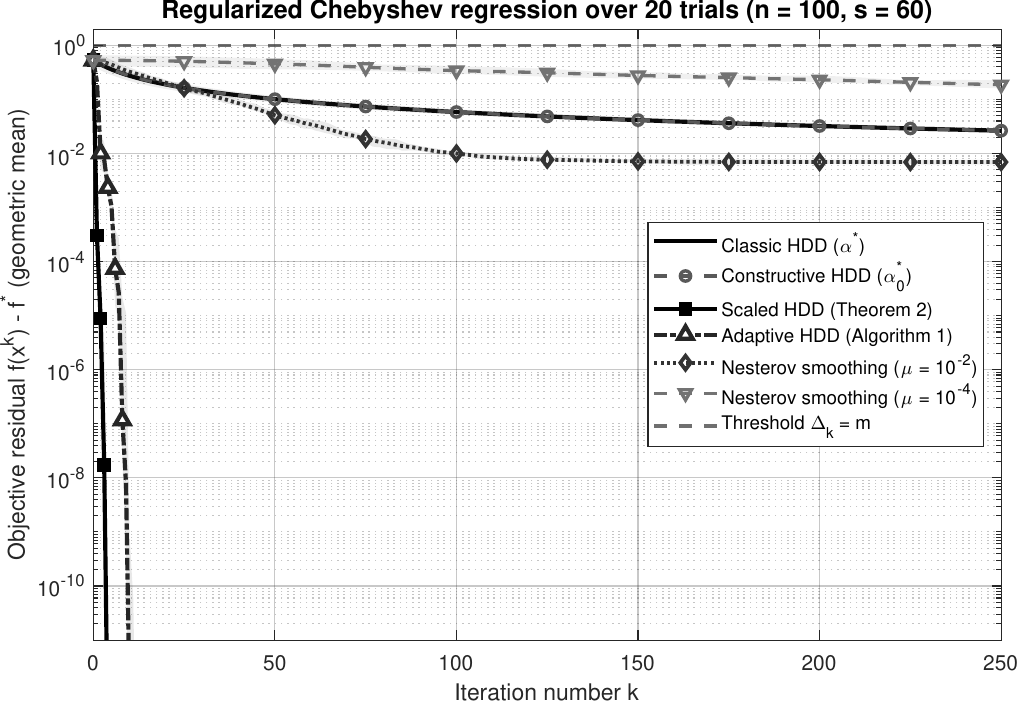}
\caption{Geometric mean convergence trajectories and interquartile ($25\%$--$75\%$) bands of $f(x^k) - f^*$ over $20$ trials on regularized Chebyshev regression with $n=100$, $s=60$.}
\label{AM_hyp_descent_fig2:chebyshev}
\end{figure}

Table~\ref{AM_hyp_descent_tab2:chebyshev} and Figure~\ref{AM_hyp_descent_fig2:chebyshev} display the following results.

Because $\Delta_0$ lies below or immediately enters the threshold $m = 1$, unscaled constant-step HDD operates in the local phase of Theorem~\ref{AM_hyp_descent_th1} and exhibits the predicted $\mathcal{O}(1/k)$ convergence rate across all $20$ instances. Note that $M_0 = M$ here because each $f_i$ has isotropic Hessian $\gamma I_n$, so $\alpha_0^* = \alpha^*$ and both constant-step trajectories coincide.

Nesterov's smoothing method faces an inherent accuracy--speed trade-off: with $\tau = 10^{-2}$, the smoothing approximation error prevents the method from reaching the tighter tolerances ($10^{-3}$ and below) within $1000$ iterations (stagnating near $7 \cdot 10^{-3}$ in Figure~\ref{AM_hyp_descent_fig2:chebyshev}), whereas setting $\tau = 10^{-4}$ increases the smoothed Lipschitz constant $L_\tau$ by two orders of magnitude, slowing initial progress (median $440$ iterations to reach $10^{-1}$).

By operating directly on the nonsmooth objective with coordinate scaling, Scaled HDD and the $f^*$-free Algorithm~\ref{AM_hyp_descent_alg:adaptive_scaled_hdd} avoid smoothing bias entirely and reach $10^{-9}$ accuracy in median $4$ ($[4, 4]$) and $10$ ($[9, 10]$) iterations, respectively.

Note that each iteration of Nesterov's smoothing requires $\mathcal{O}(sn)$ arithmetic operations, whereas each HDD iteration requires $\mathcal{O}(s^2 n)$ operations to form the dense Gram matrix in addition to solving the $s$-dimensional simplex QP. Thus, the reported iteration counts demonstrate a substantial reduction in outer iterations, but do not by themselves establish lower wall-clock time or total arithmetic cost; a systematic wall-clock comparison accounting for the simplex QP subproblem solver is left for future work.

\section{Conclusion}\label{AM_hyp_descent_sec8}

We have established a non-asymptotic convergence theory for constant-step hypodifferential descent applied to the minimization of finite maxima of $m$-strongly convex and $L$-smooth functions. Our analysis provides explicit line-search-free stepsize formulas, identifies the threshold $\Delta_k = m$ separating global linear convergence from a local $\mathcal{O}(1/k)$ upper bound, and proves that dynamically scaling the value-gap coordinate via the optimality gap establishes global linear convergence with an explicit problem-dependent contraction factor under standard active-set regularity.

A key advantage of coordinate-scaled hypodifferential descent over smoothing-based first-order methods, such as Nesterov's $\mathrm{LogSumExp}$ smoothing, lies in how it handles nonsmooth kinks. Smoothing techniques face a fundamental accuracy--conditioning dilemma: achieving target accuracy $\varepsilon$ requires a smoothing parameter $\mu = \mathcal{O}(\varepsilon)$, which inflates the smoothed gradient Lipschitz constant as $L_\mu = \mathcal{O}(1/\varepsilon)$ and degrades the iteration complexity to $\mathcal{O}(\varepsilon^{-1/2}\ln(1/\varepsilon))$. By contrast, gap-dependent Scaled HDD operates directly on the exact nonsmooth objective via a simplex QP subproblem, eliminating smoothing bias entirely and achieving linear complexity $\mathcal{O}(\ln(1/\varepsilon))$ to arbitrary target accuracy under active-set regularity. Its adaptive $f^*$-free counterpart (Algorithm~\ref{AM_hyp_descent_alg:adaptive_scaled_hdd}) guarantees strict monotonicity without knowledge of $f^*$ and exhibits fast empirical linear convergence across random trials on both ill-conditioned minimax problems and $\ell_2$-regularized Chebyshev regression.

Future work includes establishing theoretical linear convergence guarantees for the adaptive gradient-scaled rule in Algorithm~\ref{AM_hyp_descent_alg:adaptive_scaled_hdd}, extending these complexity bounds to composite minimax problems, developing active-set or bundle-type truncation strategies when $s \gg n$, and designing adaptive schemes that estimate the parameters $m$ and $L$ online.

\section*{Acknowledgments}

The author used Gemini (Google, November 2026) for language editing and assistance in structuring the manuscript and numerical simulation code. All mathematical derivations, proofs, and results were independently verified by the author. The author assumes responsibility for all content.

\subsection*{Funding}

The research was funded by the Russian Science Foundation (grant No. 26-21-00028, \url{https://rscf.ru/project/26-21-00028/}).

\bibliographystyle{unsrt}
\bibliography{references}

\end{document}